\documentclass[a4paper]{amsart}

\usepackage{amssymb}
\usepackage{graphicx}
\usepackage[noadjust]{cite}
\usepackage[hyphens]{url}
\usepackage[colorlinks=true,citecolor=black,linkcolor=black,urlcolor=black]{hyperref}
\allowdisplaybreaks
\calclayout

\theoremstyle{plain}
\newtheorem{theorem}{Theorem}[section]
\newtheorem{proposition}[theorem]{Proposition}
\newtheorem{lemma}[theorem]{Lemma}
\newtheorem{corollary}[theorem]{Corollary}

\theoremstyle{definition}
\newtheorem{definition}[theorem]{Definition}

\theoremstyle{remark}
\newtheorem{remark}[theorem]{Remark}

\numberwithin{equation}{section}

\newcommand{\I}{\mathbb{I}}
\newcommand{\R}{\mathbb{R}}
\newcommand{\E}{\mathbb{E}}
\renewcommand{\L}{\mathbb{L}}
\DeclareMathOperator{\sech}{sech}

\title[Shallow neural network surfaces in isotropic three-space]{Polynomial rigidity and entropy cones of shallow neural network surfaces in isotropic three-space}
\author[J. J. Seo]{Jin Ju Seo}
\address{Jin Ju Seo\\
Department of Mathematics\\
Korea University\\
Seoul 02841, Republic of Korea}
\email{westpearl82@gmail.com}


\begin{document}

\begin{abstract}
We study the graphs of two-variable shallow neural networks of the form $f(x,y) = \sum_{i=1}^n c_i\,\sigma(a_i x + b_i y + d_i)$ as surfaces in the simply isotropic three-space $\I^3$. In $\I^3$, the principal curvatures of the graph $z = f(x,y)$ are exactly the eigenvalues of the input-space Hessian $\nabla^2 f$, which are used in machine learning as the curvature of a neural network. Assuming that the weight vectors are pairwise non-parallel and the activation function $\sigma$ is real-analytic, we investigate the isotropic Gauss curvature $K$ and the isotropic mean curvature $H$ of these surfaces. We prove that if $H$ is constant on a nonempty connected open domain, then $\sigma$ must be a polynomial of degree at most $\max(n,2)$. In terms of neural networks, this means that non-polynomial activations such as $\tanh$ or sigmoid cannot produce zero mean curvature (ZMC) or constant mean curvature (CMC) surfaces in $\I^3$. We also classify flat ($K \equiv 0$) shallow neural network surfaces from the viewpoint of developable ruled surfaces in $\I^3$. If $n \ge 2$ and $K \equiv 0$ on the whole input plane $\R^2$, then the surface is a cylinder and $\sigma$ is a polynomial of degree at most $n - 1$. If $K \equiv 0$ only on an open subset of $\R^2$, then every non-planar flat surface with three neurons is either a quadratic cylinder or a logarithmic cone generated by $\sigma(t) = \kappa\,(t-t_0)\log|t-t_0| + \ell(t)$, which is related to the binary Shannon entropy function. For general $n \ge 3$, every flat neural network surface that is a cone, with a non-polynomial activation $\sigma$, is a logarithmic entropy cone for which the lines $a_i x + b_i y + d_i = t_0$ meet at a single point.
\end{abstract}

\maketitle

\section{Introduction}

In a series of previous studies \cite{Seo2020,Seo2025Euler,Seo2025JCMS,Seo2026BKMS,SeoYang2021,SeoYang2021CRC}, we have investigated how classical geometric concepts and surface theories in the Euclidean space $\E^3$ (or $\E^2$) and the Lorentzian space $\L^3$ (or $\L^2$) can be related to and reinterpreted in the simply isotropic space $\I^3$ (or $\I^2$). A natural way to connect these three geometries is to consider $\R^3 \ni (x,y,z)$ equipped with the one-parameter family of metrics
\begin{equation}\label{eq:metric_family}
ds_\epsilon^2 := dx^2 + dy^2 + \epsilon\,dz^2
\end{equation}
for $\epsilon \in \R$. When $\epsilon = 1$ or $\epsilon = -1$, we obtain the Euclidean three-space $\E^3$ or the Lorentzian three-space $\L^3$, respectively, whereas setting $\epsilon = 0$ leads to the simply isotropic three-space $\I^3$.

In the present paper, we apply the surface theory of $\I^3$ to one-hidden-layer (shallow) neural networks of two variables,
\begin{equation}\label{eq:intro_f}
f(x,y) = \sum_{i=1}^n c_i\,\sigma(a_i x + b_i y + d_i),
\end{equation}
where $\sigma$ is an activation function and $a_i, b_i, c_i, d_i \in \R$ are constants. The eigenvalues of the Hessian $\nabla^2 f$ with respect to the input coordinates $(x,y)$, not with respect to the network parameters, are used in machine learning as the curvature of a neural network. For example, Singla and Feizi \cite{SinglaFeizi2020} called these eigenvalues the curvature of the network and computed certificates of adversarial robustness from their upper bounds (see also Moosavi-Dezfooli et al.\ \cite{Moosavi2019} for curvature regularization with respect to inputs and Sitzmann et al.\ \cite{Sitzmann2020} for input-space gradients and Laplacians in implicit neural representations). In $\I^3$, these eigenvalues are exactly the principal curvatures of the graph $z = f(x,y)$ \cite{PottmannLiu2007,Sachs1990,SeoYang2021}. For $\epsilon = 0$ in \eqref{eq:metric_family}, the first fundamental form of the graph is $dx^2 + dy^2$ and its second fundamental form is given by the second derivatives $f_{ij}$ (Lemma~\ref{lem:graph_gauss}), so the curvatures of the graph in $\I^3$ are expressed by the second derivatives of $f$ alone, whereas those in $\E^3$ and $\L^3$ also involve the first derivatives $f_x$ and $f_y$ (see \eqref{eq:HE_HL}). By viewing $z = f(x,y)$ as a surface in $\I^3$, we can apply to shallow neural networks the theory of developable ruled surfaces in $\I^3$ (cylinders, cones, and tangent developables), isotropic parallel surfaces \cite{SeoYang2021}, the global cylinder theorem \cite{Hartman1959,Massey1962}, and the isotropic Gauss map.

From the viewpoint of approximation theory, each summand $c_i\,\sigma(a_i x + b_i y + d_i)$ in \eqref{eq:intro_f} is a ridge function (plane wave) \cite{Cybenko1989,LinPinkus1993,LoganShepp1975,Pinkus2015}. When $n = 2$ and the weight vectors $w_1 = (a_1, b_1)$ and $w_2 = (a_2, b_2)$ are linearly independent, the graph $z = f(x,y)$ is a translation surface in $\I^3$ if $w_1 \perp w_2$, and otherwise an \emph{affine translation surface of the first kind} in $\I^3$ \cite{LiuYu2013,AydinErgut2017}. Minimal affine translation surfaces in $\E^3$ were classified by Liu and Yu \cite{LiuYu2013}, while translation surfaces and affine translation surfaces of the first kind with constant curvature or of Weingarten type in $\I^3$ were studied by Milin \v{S}ipu\v{s} \cite{MilinSipus2014}, Aydin \cite{Aydin2016}, and Aydin and Erg\"ut \cite{AydinErgut2017}. For $n \ge 3$, however, the graph is in general no longer a translation surface, and $K$ contains a term for every pair of neurons (see Lemma~\ref{lem:curv_formulas}).

Graphs of functions arising in applications have been studied as surfaces in $\I^3$ before. Koenderink and van Doorn \cite{KoenderinkvanDoorn2002} showed that the image space, consisting of the image plane and the intensity, is a Cayley--Klein geometry with a single isotropic direction, and Pottmann and Opitz \cite{PottmannOpitz1994} used isotropic geometry for the curvature analysis and visualization of functions. For production functions in economics, Chen, Decu, and Verstraelen \cite{ChenDecuVerstraelen2014} studied the graphs of Cobb--Douglas and CES functions via isotropic geometry, and Aydin and Erg\"ut \cite{AydinErgut2016} classified the graphs of product production functions $f(x)g(y)$ with constant curvature in $\I^3$. These functions are built from products or compositions of functions of the individual coordinates. In contrast, the shallow neural network \eqref{eq:intro_f} is a sum of $n$ ridge functions with the same activation function $\sigma$ in pairwise non-parallel directions, and $n$ may exceed the number of variables.

Our goal in this article is to investigate the isotropic curvatures $H$ and $K$ of the shallow neural network surface $z = f(x,y)$ in $\I^3$ under the assumptions that the weight vectors $w_i = (a_i,b_i)$ are pairwise non-parallel and $\sigma$ is real-analytic. The condition $H \equiv h$ is the Poisson equation $\Delta f = 2h$ and $K \equiv 0$ is the homogeneous Monge--Amp\`ere equation, so we ask which sums of ridge functions with a common activation function $\sigma$ satisfy these equations. Constant mean curvature on an open set and, for $n \ge 2$, flatness on the whole plane $\R^2$ force $\sigma$ to be a polynomial, whereas flatness on an open subdomain also allows the function $(t - t_0)\log|t - t_0|$ related to the binary entropy. The main results are the global classification of flat surfaces (Theorem~\ref{thm:global}) and the local classification for $n = 3$ (Theorem~\ref{thm:n3}), which yields the logarithmic entropy cone. Theorem~\ref{thm:n3} is analogous to the result of Liu and Yu \cite{LiuYu2013} on minimal affine translation surfaces in $\E^3$: there the minimal surface equation for a sum of two functions of linear forms leads to the affine Scherk surfaces, and here the equation $K \equiv 0$ for a sum of three ridge functions leads to the logarithmic entropy cone. In a special case, the logarithmic entropy cone is given by the binary Shannon entropy function, which also appears in the cross-entropy loss used for binary classification (Remark~\ref{rmk:cone}).

Proposition~\ref{prop:cmc} also has a meaning for physics-informed neural networks \cite{Raissi2019}, which solve partial differential equations approximately by training a neural network so that the residual of the equation becomes small. For the Poisson equation $\Delta f = 2h$, the proposition shows that if $\sigma$ is $\tanh$ or the sigmoid function and the weights are pairwise non-parallel, then the residual $\Delta f - 2h$ of a shallow neural network cannot vanish identically on any open set, although such networks can approximate any continuous function uniformly on compact sets \cite{Cybenko1989}.

This article is organized as follows: In Section~2, we review the guiding principle and basic surface theory of $\I^3$ from \cite{PottmannLiu2007,Sachs1990,SeoYang2021}, discuss developable ruled surfaces in $\I^3$, and derive the fundamental formulas for $H$ and $K$ of shallow neural network surfaces. In Section~3, we prove the polynomial rigidity of constant mean curvature neural network surfaces, show how the Weingarten and linear Weingarten conditions for $n = 2$ follow from the classification of affine translation surfaces of the first kind \cite{AydinErgut2017}, and establish the global classification of flat neural network surfaces on $\R^2$ for all $n \ge 2$. In Section~4, we prove the complete local classification of flat neural network surfaces for $n = 3$, classify conical flat neural network surfaces for arbitrary $n \ge 3$, present explicit examples of cubic cylinders for $n = 4$, and observe that the flat classification also holds for neural network surfaces in $\E^3$ and $\L^3$.

\section{Preliminaries}

\subsection{Guiding principle and curvatures of surfaces in \texorpdfstring{$\I^3$}{I3}}

We briefly recall the basic differential geometry of surfaces in the simply isotropic three-space $\I^3$ following the notation and definitions of \cite{PottmannLiu2007,Sachs1990,SeoYang2021}. By the guiding principle in \cite[Section~2.1]{SeoYang2021}, which comes from the family of metrics \eqref{eq:metric_family}, if $+1$ in an expression for an object in $\E^3$ changes to $-1$ in the corresponding expression in $\L^3$, then replacing it with $0$ gives the corresponding expression in $\I^3$. For example, for the graph $z = f(x,y)$ viewed as a surface in $\E^3$ or in $\L^3$, the mean curvature $H_{\E}$ (or $H_{\L}$) is given by
\begin{equation}\label{eq:HE_HL}
H_{\E} \ (\text{or } H_{\L}) = \frac{(1 \pm f_y^2)f_{xx} \mp 2f_x f_y f_{xy} + (1 \pm f_x^2)f_{yy}}{2\sqrt{\bigl(1 \pm (f_x^2 + f_y^2)\bigr)^3}}.
\end{equation}
If we apply the guiding principle to \eqref{eq:HE_HL}, we obtain
\begin{equation}\label{eq:H_guide}
H_{\I} = \frac{f_{xx} + f_{yy}}{2},
\end{equation}
which is indeed the isotropic mean curvature of the graph $z = f(x,y)$ in $\I^3$ \cite{PottmannLiu2007,SeoYang2021}.

More precisely, the isotropic inner product on $\I^3$ is defined by
\begin{equation}\label{eq:inner}
\langle (x_1, y_1, z_1), (x_2, y_2, z_2) \rangle_{\I} := x_1 x_2 + y_1 y_2.
\end{equation}
A line parallel to the $z$-axis is called a \emph{vertical} (or \emph{isotropic}) line, and a plane containing a vertical line is called a \emph{vertical} (or \emph{isotropic}) plane (see \cite[Definition~4.8]{SeoYang2021CRC} for $\I^2$, and \cite[Section~2.1]{PottmannLiu2007}).

\begin{definition}[\cite{PottmannLiu2007,SeoYang2021}]\label{def:sphere_gauss}
The set
\begin{equation}\label{eq:P2}
\mathbb{P}^2 := \left\{(x,y,z) + (0,0,1) \in \I^3 : z = \tfrac{1}{2}(x^2 + y^2)\right\}
\end{equation}
is called the \emph{standard isotropic unit sphere} \cite[Definition~5]{SeoYang2021}. For any regular surface $S \subset \I^3$ without vertical tangent planes (see \cite[Remark~16]{SeoYang2021}), the \emph{isotropic Gauss map} $\mathcal{G} : S \to \mathbb{P}^2$ is defined so that $\mathcal{G}(P)$ is the unique point in $\mathbb{P}^2$ whose tangent plane is parallel to the tangent plane of $S$ at $P$ \cite[Definition~6]{SeoYang2021}. (In \cite{SeoYang2021}, the Gauss map was denoted by $\sigma$; here we denote it by $\mathcal{G}$ in order to reserve $\sigma$ for the activation function.)
\end{definition}

For a graph surface $X(x,y) = (x,y,f(x,y))$, we have the following explicit expressions from \cite[Lemmas~7, 9, and 15]{SeoYang2021}.

\begin{lemma}[\cite{PottmannLiu2007,SeoYang2021}]\label{lem:graph_gauss}
Let $X(x,y) = (x,y,f(x,y))$ be a smooth graph surface in $\I^3$ defined on an open domain $\Omega \subset \R^2$. Then:
\begin{enumerate}
\item[(1)] The isotropic Gauss map $\mathcal{G} \circ X$, which we also denote by $\mathcal{G}$, is given by
\begin{equation}\label{eq:G_graph}
\mathcal{G}(x,y) = \left(f_x(x,y),\, f_y(x,y),\, \tfrac{1}{2}\bigl(f_x(x,y)^2 + f_y(x,y)^2\bigr)\right) + (0,0,1).
\end{equation}
With $\Pi(x,y,z) := (x,y,0)$, the top view $\Pi \circ \mathcal{G} = (f_x, f_y, 0)$ is identified with the Euclidean gradient $\nabla f = (f_x, f_y)$.
\item[(2)] The shape operator $S(a X_x + b X_y) := a \mathcal{G}_x + b \mathcal{G}_y$ \cite[Definition~10]{SeoYang2021} satisfies
\begin{equation}\label{eq:shape_op}
\begin{pmatrix} \mathcal{G}_x \\ \mathcal{G}_y \end{pmatrix} = \begin{pmatrix} f_{xx} & f_{xy} \\ f_{yx} & f_{yy} \end{pmatrix} \begin{pmatrix} X_x \\ X_y \end{pmatrix}.
\end{equation}
\item[(3)] The first fundamental form $g_{ij} := \langle X_i, X_j \rangle_{\I}$ and the second fundamental form $A_{ij} := \langle X_i, \mathcal{G}_j \rangle_{\I}$ \cite[Definition~12]{SeoYang2021} are given by $g_{ij} = \delta_{ij}$ and $A_{ij} = f_{ij}$. Consequently, the isotropic Gauss curvature $K_{\I} := \det(g^{-1}A)$ and the isotropic mean curvature $H_{\I} := \frac{1}{2}\operatorname{tr}(g^{-1}A)$ are given by
\begin{align}
K_{\I} &= f_{xx}f_{yy} - f_{xy}^2, \label{eq:K}\\
H_{\I} &= \tfrac{1}{2}(f_{xx} + f_{yy}). \label{eq:H}
\end{align}
\end{enumerate}
\end{lemma}

\begin{proof}
See \cite[Lemmas~7, 9, and 15]{SeoYang2021}.
\end{proof}

Except when comparing them with the curvatures in $\E^3$ and $\L^3$, we simply write $K$ and $H$ for $K_{\I}$ and $H_{\I}$ in what follows.

By \cite[Lemma~17, Definition~18, Lemma~19, and Corollary~21]{SeoYang2021}, the group of isotropic isometries $ISO(\I^3)$ consists of affine transformations of the form
\begin{equation}\label{eq:isometry}
F\begin{pmatrix} x \\ y \\ z \end{pmatrix} = \begin{pmatrix} \multicolumn{2}{c}{\smash{\raisebox{-.5\normalbaselineskip}{$R$}}} & 0 \\ \multicolumn{2}{c}{} & 0 \\ g & h & \pm 1 \end{pmatrix}\begin{pmatrix} x \\ y \\ z \end{pmatrix} + \begin{pmatrix} x_0 \\ y_0 \\ z_0 \end{pmatrix}, \qquad R \in O(2), \quad g, h, x_0, y_0, z_0 \in \R,
\end{equation}
and the curvatures $K$ and $H$ are invariant under any $F \in ISO(\I^3)$ (up to the sign of $H$ when the vertical orientation is reversed). In particular, adding a polynomial of degree at most $1$ to $f(x,y)$ corresponds to an isotropic rotation \cite[Section~3]{SeoYang2021} and a vertical translation in \eqref{eq:isometry}, which leaves the second derivatives $f_{ij}$ and hence both $K$ and $H$ unchanged.

A surface $z = f(x,y)$ in $\I^3$ is called \emph{flat} (or \emph{developable}) if $K \equiv 0$, and a \emph{zero mean curvature} (\emph{ZMC}) surface if $H \equiv 0$. The Euclidean Gauss curvature of the graph $z = f(x,y)$ in $\E^3$ is
\begin{equation}\label{eq:KE}
K_{\E} = \frac{f_{xx}f_{yy} - f_{xy}^2}{(1 + f_x^2 + f_y^2)^2} = \frac{K_{\I}}{(1 + f_x^2 + f_y^2)^2},
\end{equation}
so the graph is flat in $\I^3$ if and only if it is flat in $\E^3$. Hence, by the classical results on developable surfaces in $\E^3$, a non-planar flat graph is, on an open dense subset, locally a piece of a \emph{generalized cylinder} (parallel rulings), a \emph{generalized cone} (rulings concurrent at a vertex), or a \emph{tangent developable surface} (rulings tangent to a space curve) \cite{Sachs1990}.

\subsection{Shallow neural network surfaces and curvature formulas}

We consider a shallow (one-hidden-layer) neural network of width $n \ge 1$ given by
\begin{equation}\label{eq:f}
f(x,y) = \sum_{i=1}^{n} c_i\,\sigma(u_i), \qquad u_i := a_i x + b_i y + d_i,
\end{equation}
where $\sigma$ is a real-valued activation function and $a_i, b_i, c_i, d_i \in \R$ are constants. Throughout this paper, we make the following assumptions:
\begin{align}
& c_i \neq 0, \qquad w_i := (a_i, b_i) \neq (0,0) \quad (1 \le i \le n), \label{eq:as1}\\
& D_{ij} := a_i b_j - a_j b_i \neq 0 \quad (i \neq j), \label{eq:as2}\\
& \sigma \text{ is real-analytic on an open interval } I \subset \R. \label{eq:as3}
\end{align}
Assumption \eqref{eq:as2} means that the weight directions $w_i$ are pairwise non-parallel. We take the domain $\Omega \subset \R^2$ to be a nonempty connected open set such that $u_i(x,y) \in I$ for all $(x,y) \in \Omega$ and all $1 \le i \le n$. For brevity, we write
\begin{equation}\label{eq:s}
s_i := c_i\,\sigma''(u_i) \quad (1 \le i \le n).
\end{equation}

\begin{lemma}[Curvature formulas]\label{lem:curv_formulas}
For the shallow neural network surface $z = f(x,y)$ given by \eqref{eq:f}, the second partial derivatives are
\begin{align}
f_{xx} &= \sum_{i=1}^n a_i^2\,s_i, \label{eq:fxx}\\
f_{xy} &= \sum_{i=1}^n a_i b_i\,s_i, \label{eq:fxy}\\
f_{yy} &= \sum_{i=1}^n b_i^2\,s_i, \label{eq:fyy}
\end{align}
and the isotropic mean curvature $H$ and Gauss curvature $K$ are given by
\begin{align}
2H &= \sum_{i=1}^n (a_i^2 + b_i^2)\,s_i = \sum_{i=1}^n |w_i|^2\,s_i, \label{eq:Hformula}\\
K &= \sum_{1 \le i < j \le n} D_{ij}^2\,s_i s_j. \label{eq:Kformula}
\end{align}
\end{lemma}

\begin{proof}
Differentiating \eqref{eq:f} twice gives \eqref{eq:fxx}, \eqref{eq:fxy}, and \eqref{eq:fyy}, and \eqref{eq:Hformula} follows from \eqref{eq:H}. By \eqref{eq:K},
\begin{align}
K &= \sum_{i=1}^n \sum_{j=1}^n (a_i^2 b_j^2 - a_i b_i a_j b_j)\,s_i s_j \notag\\
  &= \sum_{1 \le i < j \le n} (a_i^2 b_j^2 + a_j^2 b_i^2 - 2a_i b_i a_j b_j)\,s_i s_j \notag\\
  &= \sum_{1 \le i < j \le n} D_{ij}^2\,s_i s_j. \label{eq:K1}
\end{align}
\end{proof}

\section{Polynomial rigidity}

In this section, we show that constant mean curvature, the Weingarten conditions for $n = 2$, flatness for $n = 2$, and flatness on the whole plane $\R^2$ for $n \ge 2$ each force the activation function $\sigma$ to be a polynomial.

\subsection{Mean curvature and Weingarten conditions}

In \cite[Section~7]{SeoYang2021}, we observed that if the graph of $z = f(x,y)$ in $\I^3$ is of CMC-$h$, then $f(x,y) = f_0(x,y) + \frac{h}{2}(x^2 + y^2)$ for some ZMC surface $z = f_0(x,y)$; the converse also holds by \eqref{eq:H}. We now prove that for a shallow neural network \eqref{eq:f}, the condition $H \equiv h$ forces the activation function $\sigma$ to be a polynomial. The elimination argument in the proof is the same as that of the classical uniqueness theorem for sums of ridge functions: if $w_1, \dots, w_m \in \R^2$ are pairwise linearly independent and $g_1, \dots, g_m$ are continuous functions with $\sum_{i=1}^m g_i(w_i \cdot (x,y)) = 0$ on $\R^2$, then each $g_i$ is a polynomial of degree at most $m - 2$ \cite{BuhmannPinkus1999}, \cite[Chapter~3]{Pinkus2015}.

\begin{proposition}\label{prop:cmc}
Under assumptions \eqref{eq:as1}, \eqref{eq:as2}, and \eqref{eq:as3}, if $H$ is constant on $\Omega$, then $\sigma$ is a polynomial of degree at most $\max(n,2)$. Consequently, for non-polynomial activation functions $\sigma$ such as $\tanh$ or sigmoid, a shallow neural network surface can be neither a ZMC surface nor a CMC surface in $\I^3$.
\end{proposition}

\begin{proof}
Suppose that $H \equiv h$ (constant) on $\Omega$. By \eqref{eq:Hformula} and \eqref{eq:s}, we have
\begin{equation}\label{eq:cmc1}
\sum_{i=1}^n g_i(u_i) = 2h \qquad \text{on } \Omega, \qquad g_i(t) := (a_i^2 + b_i^2)c_i\,\sigma''(t).
\end{equation}
Since $\Omega$ is a nonempty connected open set and $w_i = (a_i,b_i) \neq (0,0)$ by \eqref{eq:as1}, the image $u_i(\Omega)$ is a nonempty open subinterval of $I$ for each $1 \le i \le n$.

If $n = 1$, then \eqref{eq:cmc1} reduces to
\begin{equation}\label{eq:cmc_n1}
(a_1^2 + b_1^2)c_1\,\sigma''(u_1) = 2h \qquad \text{on } \Omega.
\end{equation}
Since $(a_1^2 + b_1^2)c_1 \neq 0$ by \eqref{eq:as1},
\begin{equation}\label{eq:cmc_n1b}
\sigma''(t) = \frac{2h}{(a_1^2 + b_1^2)c_1} \qquad \bigl(t \in u_1(\Omega)\bigr).
\end{equation}
By \eqref{eq:as3}, $\sigma''$ is constant on $I$, so $\sigma$ is a polynomial of degree at most $2$.

Now assume $n \ge 2$. As in the proof of \cite[Proposition~1]{BuhmannPinkus1999} (see also \cite[Theorem~3.1]{Pinkus2015}), for each $j \in \{1, \dots, n\}$, define the first-order linear differential operator
\begin{equation}\label{eq:dj}
\partial_j := -b_j\,\partial_x + a_j\,\partial_y.
\end{equation}
Applying $\partial_j$ to $u_i(x,y) = a_i x + b_i y + d_i$ gives
\begin{equation}\label{eq:dju}
\partial_j u_i = -b_j a_i + a_j b_i = a_j b_i - a_i b_j = -D_{ij}, \qquad \partial_j u_j = -b_j a_j + a_j b_j = 0.
\end{equation}
Therefore, by the chain rule, for any smooth univariate function $\eta$ and any $i, j \in \{1, \dots, n\}$,
\begin{equation}\label{eq:dj_chain}
\partial_j\bigl(\eta(u_i)\bigr) = \eta'(u_i)\,\partial_j u_i = -D_{ij}\,\eta'(u_i), \qquad \partial_j\bigl(\eta(u_j)\bigr) = 0.
\end{equation}
The operators $\partial_2, \dots, \partial_n$ have constant coefficients and commute with one another. By \eqref{eq:dj_chain}, for every $i \in \{2, \dots, n\}$,
\begin{equation}\label{eq:dj_kill}
(\partial_2 \partial_3 \cdots \partial_n)\bigl(g_i(u_i)\bigr) = \left(\prod_{j \in \{2,\dots,n\}\setminus\{i\}} \partial_j\right) \partial_i\bigl(g_i(u_i)\bigr) = 0,
\end{equation}
and $(\partial_2 \partial_3 \cdots \partial_n)(2h) = 0$, while each $\partial_j$ brings down a factor $-D_{1j}$ from $g_1(u_1)$. Hence applying $\partial_2 \partial_3 \cdots \partial_n$ to \eqref{eq:cmc1} gives
\begin{equation}\label{eq:cmc2}
\left(\prod_{j=2}^n (-D_{1j})\right) g_1^{(n-1)}(u_1) = 0 \qquad \text{on } \Omega.
\end{equation}
By \eqref{eq:as2}, $\prod_{j=2}^n (-D_{1j}) \neq 0$, so \eqref{eq:cmc2} gives
\begin{equation}\label{eq:cmc2b}
g_1^{(n-1)}(t) = (a_1^2 + b_1^2)c_1\,\sigma^{(n+1)}(t) = 0 \qquad \bigl(t \in u_1(\Omega)\bigr).
\end{equation}
Since $(a_1^2 + b_1^2)c_1 \neq 0$ by \eqref{eq:as1},
\begin{equation}\label{eq:cmc3}
\sigma^{(n+1)}(t) = 0 \qquad \bigl(t \in u_1(\Omega)\bigr).
\end{equation}
By \eqref{eq:as3} and the identity theorem, \eqref{eq:cmc3} holds on $I$, so $\sigma$ is a polynomial of degree at most $n$. Hence $\deg \sigma \le \max(n,2)$.
\end{proof}

The bound $\max(n,2)$ in Proposition~\ref{prop:cmc} is sharp. For $n \le 2$, $\sigma(t) = t^2$ gives CMC surfaces, and for $n \ge 3$, $\sigma(t) = t^n$ with $d_i = 0$ gives a ZMC surface by \eqref{eq:Hformula} if $c_i \neq 0$ are chosen so that $\sum_{i=1}^n c_i\,|w_i|^2 (a_i x + b_i y)^{n-2} \equiv 0$; such $c_i$ exist because the $n$ homogeneous polynomials $(a_i x + b_i y)^{n-2}$ lie in an $(n-1)$-dimensional space and any $n - 1$ of them are linearly independent. For example, $n = 3$, $\sigma(t) = t^3$, $(w_1, w_2, w_3) = \bigl((1,0),\,(0,1),\,(1,1)\bigr)$, $d_i = 0$, and $(c_1, c_2, c_3) = (-2, -2, 1)$ give the ZMC surface $z = -x^3 - y^3 + 3x^2 y + 3x y^2$.

We next consider the case of two neurons ($n = 2$). By \eqref{eq:as2}, $D_{12} = a_1 b_2 - a_2 b_1 \neq 0$, so
\begin{equation}\label{eq:pq}
p := u_1 = a_1 x + b_1 y + d_1, \qquad q := u_2 = a_2 x + b_2 y + d_2
\end{equation}
form global affine coordinates on $\R^2$, with $s_1 = s_1(p) = c_1 \sigma''(p)$ and $s_2 = s_2(q) = c_2 \sigma''(q)$. From \eqref{eq:Kformula} and \eqref{eq:Hformula}, we have
\begin{align}
K &= D_{12}^2\,s_1(p)\,s_2(q), \label{eq:K2n}\\
2H &= |w_1|^2 s_1(p) + |w_2|^2 s_2(q). \label{eq:H2n}
\end{align}
In these coordinates, the graph $z = c_1 \sigma(p) + c_2 \sigma(q)$ is a surface whose two generating functions are nonzero scalar multiples of the same activation function $\sigma$; it is a translation surface in $\I^3$ if $w_1 \perp w_2$, and otherwise an \emph{affine translation surface of the first kind} in $\I^3$. Weingarten and linear Weingarten affine translation surfaces of the first kind in $\I^3$ were classified by Aydin and Erg\"ut \cite[Theorems~3.1 and~3.2]{AydinErgut2017} (see also \cite{MilinSipus2014} for orthogonal translation surfaces). Specializing their classification to the case of a common activation function $\sigma$ yields the following consequence; we include a short direct proof for completeness.

\begin{corollary}\label{cor:n2W}
Let $n = 2$ and assume \eqref{eq:as1}, \eqref{eq:as2}, and \eqref{eq:as3}.
\begin{enumerate}
\item[(1)] $K$ and $H$ are functionally dependent, that is,
\begin{equation}\label{eq:W}
K_p H_q - K_q H_p = 0
\end{equation}
holds on $\Omega$, if and only if $\sigma$ is a polynomial of degree at most $2$.
\item[(2)] In particular, if $H$ and $K$ satisfy a linear Weingarten relation
\begin{equation}\label{eq:linW}
2aH + bK = c \qquad \text{on } \Omega
\end{equation}
for some constants $a, b, c \in \R$ with $(a,b) \neq (0,0)$, then $\sigma$ is a polynomial of degree at most $2$.
\end{enumerate}
\end{corollary}

\begin{proof}
(1) Differentiating \eqref{eq:K2n} and \eqref{eq:H2n} with respect to the independent coordinates $p$ and $q$ gives
\begin{align}
K_p &= D_{12}^2\,s_1'(p)\,s_2(q), & K_q &= D_{12}^2\,s_1(p)\,s_2'(q), \label{eq:W1}\\
2H_p &= |w_1|^2 s_1'(p), & 2H_q &= |w_2|^2 s_2'(q). \label{eq:W2}
\end{align}
Multiplying $K_p$ by $2H_q$ and $K_q$ by $2H_p$ and subtracting, we obtain
\begin{align}
2(K_p H_q - K_q H_p) &= D_{12}^2\,s_1'(p)\,s_2(q)\,|w_2|^2 s_2'(q) - D_{12}^2\,s_1(p)\,s_2'(q)\,|w_1|^2 s_1'(p) \notag\\
&= D_{12}^2\,s_1'(p)\,s_2'(q)\bigl(|w_2|^2 s_2(q) - |w_1|^2 s_1(p)\bigr). \label{eq:W3}
\end{align}
Suppose \eqref{eq:W} holds on $\Omega$. Since $D_{12} \neq 0$ and the ring of real-analytic functions on the connected open set $\Omega$ has no zero divisors, one of the three factors $s_1'(p)$, $s_2'(q)$, or $|w_2|^2 s_2(q) - |w_1|^2 s_1(p)$ must vanish identically on $\Omega$:
\begin{enumerate}
\item[(i)] If $s_1'(p) = c_1 \sigma'''(p) \equiv 0$ or $s_2'(q) = c_2 \sigma'''(q) \equiv 0$ on $\Omega$, then since $c_1 c_2 \neq 0$, we have $\sigma''' \equiv 0$ on the open subinterval $u_1(\Omega)$ or $u_2(\Omega)$, and hence $\sigma''' \equiv 0$ on $I$ by real-analyticity.
\item[(ii)] If $|w_2|^2 s_2(q) - |w_1|^2 s_1(p) \equiv 0$ on $\Omega$, then $|w_1|^2 s_1(p) = |w_2|^2 s_2(q)$ on a nonempty open rectangle $J_1 \times J_2$ in the $(p,q)$-plane (corresponding to the quadratic case~(i) in \cite[Theorem~3.1]{AydinErgut2017}). Since $p$ and $q$ are independent variables, differentiating with respect to $p$ gives $|w_1|^2 s_1'(p) = 0$, so both sides are constant and $\sigma''$ is constant on $I$.
\end{enumerate}
In every case, $\sigma$ is a polynomial of degree at most $2$. Conversely, if $\sigma$ is a polynomial of degree at most $2$, then $\sigma''$ is constant, so $s_1(p)$ and $s_2(q)$ are constants, $s_1' = s_2' \equiv 0$, and the right-hand side of \eqref{eq:W3} vanishes identically.

(2) If $b = 0$, then $a \neq 0$, so $H \equiv \frac{c}{2a}$ is constant on $\Omega$ and Proposition~\ref{prop:cmc} gives $\deg \sigma \le 2$. If $b \neq 0$, differentiating \eqref{eq:linW} gives $2a\,dH + b\,dK = 0$ on $\Omega$, so $K$ and $H$ are functionally dependent ($K_p H_q - K_q H_p = 0$ on $\Omega$) and part~(1) gives $\deg \sigma \le 2$.
\end{proof}

\begin{remark}[Connection to isotropic parallel surfaces]\label{rmk:parallel}
In \cite[Section~9, Lemmas~34 and 35]{SeoYang2021}, we proved that for any smooth surface $X$ in $\I^3$ without vertical tangent planes and any constant $\lambda \in \R$ such that the parallel surface $Y := X + \lambda\mathcal{G}$ is an immersion (that is, $1 + 2\lambda H_X + \lambda^2 K_X \neq 0$), $\mathcal{G}$ remains the isotropic Gauss map of $Y$, and the curvatures of $Y$ are given by
\begin{equation}\label{eq:parallel_curv}
\begin{gathered}
K_Y = \frac{K_X}{1 + 2\lambda H_X + \lambda^2 K_X}, \qquad
H_Y = \frac{H_X + \lambda K_X}{1 + 2\lambda H_X + \lambda^2 K_X},\\
\frac{H_Y}{K_Y} = \frac{H_X}{K_X} + \lambda.
\end{gathered}
\end{equation}
By \eqref{eq:parallel_curv},
\begin{equation}\label{eq:par_lin}
\begin{aligned}
K_Y \equiv c_0 \quad &\Longleftrightarrow \quad 2\lambda c_0 H_X + (\lambda^2 c_0 - 1)K_X = -c_0,\\
H_Y \equiv h_0 \quad &\Longleftrightarrow \quad 2(1 - 2\lambda h_0)H_X + 2\lambda(1 - \lambda h_0)K_X = 2h_0,\\
H_Y / K_Y \equiv \mu_0 \quad &\Longleftrightarrow \quad 2H_X - 2(\mu_0 - \lambda)K_X = 0.
\end{aligned}
\end{equation}
In all three cases, $X$ satisfies a non-trivial linear Weingarten relation \eqref{eq:linW}. Consequently, Corollary~\ref{cor:n2W}(2) shows that for the graph $X$ of a two-neuron network with a non-polynomial activation $\sigma$, neither $X$ nor any of its isotropic parallel surfaces $Y = X + \lambda\mathcal{G}$ can have constant Gauss curvature, constant mean curvature, or constant $H/K$.
\end{remark}

\subsection{Flatness for \texorpdfstring{$n = 2$}{n = 2} and global classification on \texorpdfstring{$\R^2$}{R2}}

We now study flat ($K \equiv 0$) shallow neural network surfaces in $\I^3$ for $n = 2$ and on the entire plane $\R^2$.

\begin{proposition}\label{prop:n2flat}
Let $n = 2$ and assume \eqref{eq:as1}, \eqref{eq:as2}, and \eqref{eq:as3}. If $\sigma$ is not a polynomial of degree at most $1$, then $K$ cannot vanish identically on any nonempty open subset of $\Omega$.
\end{proposition}

\begin{proof}
Suppose $K \equiv 0$ on a nonempty open subset $U \subset \Omega$. By \eqref{eq:K2n} and $D_{12} \neq 0$,
\begin{equation}\label{eq:n2flat}
s_1(p)\,s_2(q) = 0
\end{equation}
on a nonempty open rectangle $J_1 \times J_2 \subset U$ in the $(p,q)$-plane. Hence $s_1 \equiv 0$ on $J_1$ or $s_2 \equiv 0$ on $J_2$. Since $c_1 c_2 \neq 0$, $\sigma''$ vanishes on a nonempty open subinterval of $I$, and hence on $I$ by \eqref{eq:as3}. Thus $\sigma$ is a polynomial of degree at most $1$.
\end{proof}

\begin{figure}[ht]
\centering
\includegraphics[width=0.6\textwidth]{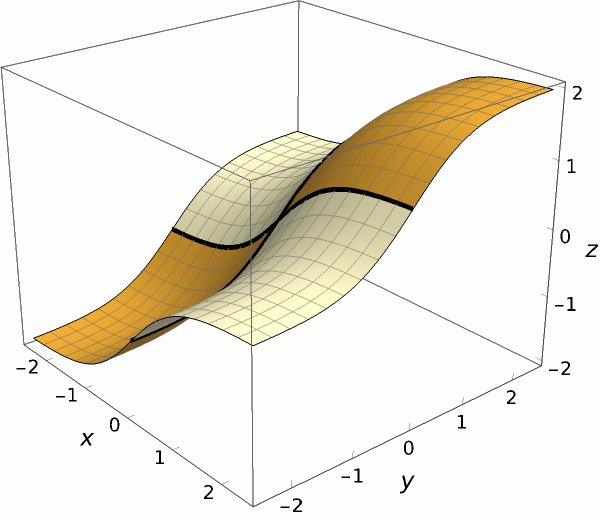}
\caption{The graph of $z = \tanh x + \tanh y$ ($n = 2$, $c_1 = c_2 = 1$, $u_1 = x$, $u_2 = y$). The region $K > 0$ is shaded dark and the region $K < 0$ light. The two black curves lie over the lines $x = 0$ and $y = 0$, on which $K = 0$.}
\label{fig:tanh}
\end{figure}

\begin{remark}\label{rmk:n2tanh}
If $\sigma(t) = \tanh t$, then $\sigma'(t) = \sech^2 t$ and
\begin{equation}\label{eq:tanh}
\sigma''(t) = -2\tanh t\,\sech^2 t,
\end{equation}
so $\sigma''(t) = 0$ holds only at $t = 0$. When $n = 2$, substituting \eqref{eq:tanh} into \eqref{eq:K2n} yields
\begin{equation}\label{eq:tanhK}
K = 4D_{12}^2\,c_1 c_2\,\tanh u_1 \tanh u_2\,\sech^2 u_1 \sech^2 u_2.
\end{equation}
The set $\{K = 0\}$ is the union of the two straight lines $u_1 = 0$ and $u_2 = 0$. Its points are parabolic except for the intersection point $u_1 = u_2 = 0$, where $s_1 = s_2 = 0$ and hence $\nabla^2 f = 0$ (a planar point). The sign of $K$ alternates across the four open regions into which these two lines divide the plane (see Figure~\ref{fig:tanh}).
\end{remark}

When the domain of the network is the entire plane $\Omega = \R^2$ (with $I = \R$), the graph is complete in $\E^3$, so cones and tangent developables are excluded and only generalized cylinders remain. This gives a global classification for arbitrary width $n \ge 2$.

\begin{theorem}[Global classification on $\R^2$]\label{thm:global}
Let $n \ge 2$, $I = \R$, and $\Omega = \R^2$, and assume \eqref{eq:as1}, \eqref{eq:as2}, and \eqref{eq:as3}. If $K \equiv 0$ on $\R^2$, then the graph $z = f(x,y)$ is a generalized cylinder in $\I^3$ and $\sigma$ is a polynomial of degree at most $n - 1$. In particular, for any non-polynomial real-analytic activation function $\sigma$ on $\R$, there is no shallow neural network surface with $n \ge 2$ neurons that is flat on all of $\R^2$.
\end{theorem}

\begin{proof}
Suppose $K \equiv 0$ on $\R^2$. Viewed as a surface in $\E^3$, the graph $X(x,y) = (x,y,f(x,y))$ has the first fundamental form
\begin{equation}\label{eq:eucl_g}
ds_{\E}^2 = dx^2 + dy^2 + (f_x\,dx + f_y\,dy)^2 \ge dx^2 + dy^2,
\end{equation}
so $X(\R^2)$ is a complete surface in $\E^3$, and its Euclidean Gauss curvature vanishes on $\R^2$ by \eqref{eq:KE}. By the theorem of Hartman--Nirenberg and Massey \cite{Hartman1959,Massey1962}, $X(\R^2)$ is a cylinder, that is, a union of straight lines parallel to a constant vector $\mathbf{e} = (e_1, e_2, e_3)$. Since $X(\R^2)$ is a graph over the $(x,y)$-plane, $(e_1, e_2) \neq (0,0)$ and
\begin{equation}\label{eq:cyl_trans}
f(x + t e_1, y + t e_2) = f(x,y) + t e_3 \qquad (\forall (x,y) \in \R^2,\ \forall t \in \R).
\end{equation}
Setting $(a_0, b_0) := (-e_2, e_1)$ and differentiating \eqref{eq:cyl_trans} with respect to $t$ at $t = 0$, we obtain
\begin{equation}\label{eq:d0f}
\partial_0 f = -e_3 \quad \text{on } \R^2, \qquad \partial_0 := -b_0\,\partial_x + a_0\,\partial_y = -e_1\,\partial_x - e_2\,\partial_y.
\end{equation}

By \eqref{eq:f} and \eqref{eq:d0f},
\begin{equation}\label{eq:cyl2}
\sum_{i=1}^n c_i\,(\partial_0 u_i)\,\sigma'(u_i) = -e_3 \qquad \text{on } \R^2.
\end{equation}
By \eqref{eq:as2}, $\partial_0 u_i = a_0 b_i - a_i b_0 = 0$ holds for at most one index $i$. Relabeling the neurons so that $\partial_0 u_1 \neq 0$ and applying $\partial_2 \partial_3 \cdots \partial_n$ to \eqref{eq:cyl2} as in the proof of Proposition~\ref{prop:cmc}, we obtain
\begin{equation}\label{eq:cyl3}
c_1\,(\partial_0 u_1) \left(\prod_{j=2}^n (-D_{1j})\right) \sigma^{(n)}(u_1) = 0 \qquad \text{on } \R^2.
\end{equation}
Since $c_1\,\partial_0 u_1 \neq 0$, $D_{1j} \neq 0$ for all $j \ge 2$, and $u_1(\R^2) = \R$, we have $\sigma^{(n)} \equiv 0$ on $\R$. Hence $\sigma$ is a polynomial of degree at most $n - 1$.
\end{proof}

\section{Local classification of flat neural network surfaces}

In this section, we study flat ($K \equiv 0$) shallow neural network surfaces in $\I^3$ on open subdomains of $\R^2$. We first establish the complete local classification for $n = 3$, and then classify conical flat neural network surfaces for arbitrary width $n \ge 3$.

We first assume $n = 3$. By \eqref{eq:as2}, $w_1 = (a_1,b_1)$ and $w_2 = (a_2,b_2)$ are linearly independent, so we can write
\begin{equation}\label{eq:w3}
w_3 = \alpha w_1 + \beta w_2, \qquad D_{13} = \beta D_{12}, \qquad D_{23} = -\alpha D_{12},
\end{equation}
and $\alpha \neq 0$, $\beta \neq 0$ by \eqref{eq:as2}. In the coordinates $(p,q) = (u_1, u_2)$ from \eqref{eq:pq},
\begin{equation}\label{eq:u3}
u_3 = \alpha p + \beta q + \gamma, \qquad \gamma := d_3 - \alpha d_1 - \beta d_2.
\end{equation}
Substituting \eqref{eq:w3} into \eqref{eq:Kformula} for $n = 3$ gives
\begin{equation}\label{eq:K3}
\frac{K}{D_{12}^2} = s_1 s_2 + \beta^2 s_1 s_3 + \alpha^2 s_2 s_3.
\end{equation}

\begin{theorem}[Local classification for $n = 3$]\label{thm:n3}
Let $n = 3$, assume \eqref{eq:as1}, \eqref{eq:as2}, and \eqref{eq:as3}, and suppose that $\sigma$ is not a polynomial of degree at most $1$. Then $K \equiv 0$ on $\Omega$ if and only if one of the following two cases holds:
\begin{enumerate}
\item[(i)] $\sigma$ is a quadratic polynomial and
\begin{equation}\label{eq:quad}
\frac{\alpha^2}{c_1} + \frac{\beta^2}{c_2} + \frac{1}{c_3} = 0;
\end{equation}
\item[(ii)] there exist constants $\kappa \neq 0$, $t_0 \notin I$, and a polynomial $\ell(t)$ of degree at most $1$ such that
\begin{equation}\label{eq:ent}
\sigma(t) = \kappa\,(t - t_0)\log|t - t_0| + \ell(t) \qquad (t \in I),
\end{equation}
and
\begin{align}
c_1 &= -\alpha c_3, \qquad c_2 = -\beta c_3, \label{eq:entc}\\
\gamma &= t_0 (1 - \alpha - \beta). \label{eq:entg}
\end{align}
\end{enumerate}
\end{theorem}

\begin{proof}
Suppose first that $K \equiv 0$ on $\Omega$. Since $\sigma$ is not a polynomial of degree at most $1$, the zeros of $\sigma''$ in $I$ are isolated by \eqref{eq:as3}, and we can choose a nonempty connected open subset $V \subset \Omega$ on which $s_1 s_2 s_3 \neq 0$. Dividing \eqref{eq:K3} by $s_1 s_2 s_3$ on $V$ yields
\begin{equation}\label{eq:fe}
\alpha^2 \varphi_1(p) + \beta^2 \varphi_2(q) + \varphi_3(\alpha p + \beta q + \gamma) = 0 \qquad \text{on } V, \qquad \varphi_i := \frac{1}{s_i}.
\end{equation}
Differentiating \eqref{eq:fe} with respect to $p$ gives
\begin{equation}\label{eq:fe1}
\alpha^2 \varphi_1'(p) + \alpha\,\varphi_3'(\alpha p + \beta q + \gamma) = 0 \qquad \text{on } V,
\end{equation}
and differentiating \eqref{eq:fe1} with respect to $q$ gives
\begin{equation}\label{eq:fe2}
\alpha\beta\,\varphi_3''(\alpha p + \beta q + \gamma) = 0 \qquad \text{on } V.
\end{equation}
Since $\alpha\beta \neq 0$, $\varphi_3$ is a polynomial of degree at most $1$ on $u_3(V)$. Then \eqref{eq:fe1} and the derivative of \eqref{eq:fe} with respect to $q$ show that there exist constants $m, k, k_1, k_2 \in \R$ such that
\begin{equation}\label{eq:phi}
\varphi_3(r) = m r + k, \qquad \varphi_1(p) = -\frac{m}{\alpha}\,p + k_1, \qquad \varphi_2(q) = -\frac{m}{\beta}\,q + k_2
\end{equation}
on $u_3(V)$, $u_1(V)$, and $u_2(V)$, respectively. Substituting \eqref{eq:phi} into \eqref{eq:fe}, we see that the terms in $p$ and $q$ cancel, and we obtain
\begin{equation}\label{eq:const}
\alpha^2 k_1 + \beta^2 k_2 + m\gamma + k = 0.
\end{equation}
By \eqref{eq:s}, \eqref{eq:phi} gives
\begin{equation}\label{eq:ext}
\begin{gathered}
c_3(m t + k)\,\sigma''(t) = 1,\\
c_1\!\left(-\frac{m}{\alpha}\,t + k_1\right)\sigma''(t) = 1, \qquad c_2\!\left(-\frac{m}{\beta}\,t + k_2\right)\sigma''(t) = 1
\end{gathered}
\end{equation}
on $u_3(V)$, $u_1(V)$, and $u_2(V)$, respectively. Since both sides of these three equations are real-analytic on $I$, the equations hold on $I$ by the identity theorem. Hence $\sigma'' \neq 0$ on $I$ and
\begin{equation}\label{eq:three}
\begin{split}
\frac{1}{\sigma''(t)} &= c_3(m t + k) = c_1\!\left(-\frac{m}{\alpha}\,t + k_1\right)\\
&= c_2\!\left(-\frac{m}{\beta}\,t + k_2\right) \qquad (t \in I).
\end{split}
\end{equation}

If $m = 0$, then $\sigma''$ is a nonzero constant $2\kappa$ on $I$ by \eqref{eq:three}, so $\sigma$ is a quadratic polynomial, and
\begin{equation}\label{eq:kkk}
k = \frac{1}{2\kappa c_3}, \qquad k_1 = \frac{1}{2\kappa c_1}, \qquad k_2 = \frac{1}{2\kappa c_2}.
\end{equation}
Substituting \eqref{eq:kkk} into \eqref{eq:const} gives \eqref{eq:quad}.

If $m \neq 0$, then by \eqref{eq:three},
\begin{equation}\label{eq:sig2}
\sigma''(t) = \frac{\kappa}{t - t_0}, \qquad \kappa := \frac{1}{c_3 m} \neq 0, \quad t_0 := -\frac{k}{m},
\end{equation}
and $t_0 \notin I$ since $c_3(m t + k)\,\sigma''(t) = 1$ on $I$. Integrating \eqref{eq:sig2} twice on $I$ gives
\begin{equation}\label{eq:ent_int}
\begin{gathered}
\sigma'(t) = \kappa \log|t - t_0| + C_1,\\
\sigma(t) = \kappa\,(t - t_0)\log|t - t_0| + (C_1 - \kappa)t + C_2,
\end{gathered}
\end{equation}
which is \eqref{eq:ent}. Comparing the coefficients of $t$ in \eqref{eq:three} gives \eqref{eq:entc}, and comparing the constant terms gives
\begin{equation}\label{eq:k12}
k_1 = -\frac{k}{\alpha}, \qquad k_2 = -\frac{k}{\beta}.
\end{equation}
Substituting \eqref{eq:k12} and $k = -m t_0$ into \eqref{eq:const} gives \eqref{eq:entg}.

Conversely, in case~(i), we have $s_i = 2\kappa c_i$ with $\sigma'' = 2\kappa$, and by \eqref{eq:K3} and \eqref{eq:quad},
\begin{equation}\label{eq:conv1}
\begin{split}
\frac{K}{D_{12}^2} &= 4\kappa^2\,(c_1 c_2 + \beta^2 c_1 c_3 + \alpha^2 c_2 c_3)\\
&= 4\kappa^2 c_1 c_2 c_3 \left(\frac{\alpha^2}{c_1} + \frac{\beta^2}{c_2} + \frac{1}{c_3}\right) = 0.
\end{split}
\end{equation}
In case~(ii), $U_i := u_i - t_0 \neq 0$ on $\Omega$ since $t_0 \notin I$, and \eqref{eq:u3} and \eqref{eq:entg} give
\begin{equation}\label{eq:U3}
U_3 = \alpha U_1 + \beta U_2.
\end{equation}
By \eqref{eq:ent} and \eqref{eq:entc},
\begin{equation}\label{eq:sU}
s_1 = -\frac{\alpha\kappa c_3}{U_1}, \qquad s_2 = -\frac{\beta\kappa c_3}{U_2}, \qquad s_3 = \frac{\kappa c_3}{U_3}.
\end{equation}
Substituting \eqref{eq:sU} into \eqref{eq:K3} and using \eqref{eq:U3}, we obtain
\begin{equation}\label{eq:conv}
\frac{K}{D_{12}^2} = \frac{\alpha\beta\,\kappa^2 c_3^2}{U_1 U_2 U_3}\,(U_3 - \beta U_2 - \alpha U_1) = 0 \qquad \text{on } \Omega.
\end{equation}
\end{proof}

\begin{figure}[ht]
\centering
\includegraphics[width=0.55\textwidth]{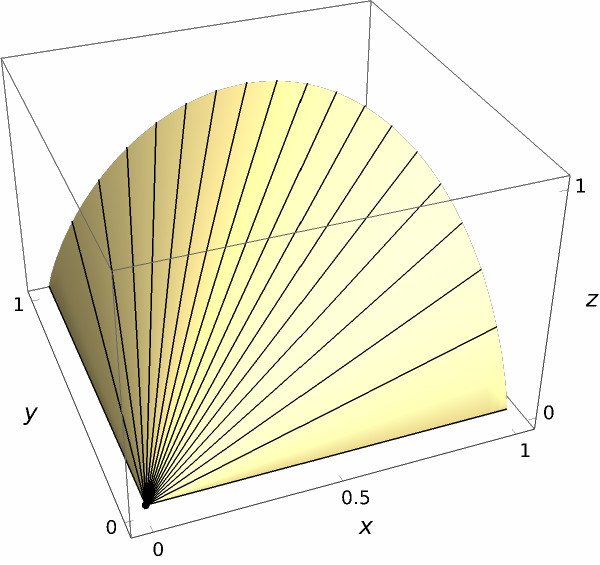}
\caption{The logarithmic entropy cone $z = (x + y)\log(x + y) - x\log x - y\log y$ over $x > 0$, $y > 0$, given by $\sigma(t) = t\log t$, $u_1 = x$, $u_2 = y$, $u_3 = x + y$, and $(c_1, c_2, c_3) = (-1, -1, 1)$. The black segments are rulings through the vertex at the origin.}
\label{fig:cone}
\end{figure}

\begin{remark}[Conical geometry and the binary entropy function]\label{rmk:cone}
In terms of the developable ruled surfaces of $\I^3$, Theorem~\ref{thm:n3}(i) gives a parabolic cylinder, whereas Theorem~\ref{thm:n3}(ii) gives a cone. Indeed, in case~(ii), subtracting the polynomial $\sum_{i=1}^3 c_i\,\ell(u_i)$ of degree at most $1$ from $f$ in \eqref{eq:f} leaves
\begin{equation}\label{eq:cone}
f = \kappa c_3\bigl(U_3 \log|U_3| - \alpha U_1 \log|U_1| - \beta U_2 \log|U_2|\bigr).
\end{equation}
For any $\lambda > 0$, replacing $(U_1, U_2)$ by $(\lambda U_1, \lambda U_2)$ sends $U_3$ to $\lambda U_3$ by \eqref{eq:U3}, and transforms $f$ into
\begin{equation}\label{eq:hom}
\lambda f + \kappa c_3\,\lambda\log\lambda\,(U_3 - \alpha U_1 - \beta U_2) = \lambda f.
\end{equation}
Thus $f$ is positively homogeneous of degree $1$ in $(U_1, U_2)$, and its graph is a cone in $\I^3$ whose vertex lies over the common intersection point $U_1 = U_2 = U_3 = 0$ of the three lines $u_i = t_0$. The top view of the isotropic Gauss map
\begin{equation}\label{eq:cone_grad}
\nabla f = \kappa c_3\left(\alpha\log\left|\frac{U_3}{U_1}\right|w_1 + \beta\log\left|\frac{U_3}{U_2}\right|w_2\right)
\end{equation}
depends only on the ratio $U_1 : U_2$, and is therefore constant along each ruling ray through the vertex. In particular, the graph of a three-neuron shallow neural network can be a cylinder or a cone in $\I^3$, but never a tangent developable surface.

When $\alpha = \beta = 1$, \eqref{eq:cone} is a constant multiple of
\begin{equation}\label{eq:entropy}
(U_1 + U_2)\log(U_1 + U_2) - U_1 \log U_1 - U_2 \log U_2
\end{equation}
on the quadrant $U_1 > 0, U_2 > 0$, which equals $(U_1 + U_2)\,h\!\left(\frac{U_1}{U_1 + U_2}\right)$ for the binary Shannon entropy function $h(\theta) = -\theta\log\theta - (1-\theta)\log(1-\theta)$ (see Figure~\ref{fig:cone}). Since $t_0 \notin I$, we have $I \neq \R$, so Theorem~\ref{thm:n3}(ii) does not contradict Theorem~\ref{thm:global}.

For the surface in Figure~\ref{fig:cone}, \eqref{eq:cone_grad} becomes
\begin{equation}\label{eq:cone_grad_ex}
\nabla f = \bigl(-\log\theta,\, -\log(1 - \theta)\bigr), \qquad \theta := \frac{x}{x + y},
\end{equation}
so the top view of its isotropic Gauss map lies on the curve $e^{-X} + e^{-Y} = 1$ in the $(X,Y)$-plane. The principal curvatures of the graph are $0$ in the direction $(x,y)$ of the rulings and
\begin{equation}\label{eq:cone_H}
2H = f_{xx} + f_{yy} = -\frac{x^2 + y^2}{xy(x + y)}
\end{equation}
in the orthogonal direction $(-y,x)$. Here $-\log\theta$ and $-\log(1 - \theta)$ are the values of the binary cross-entropy loss for the two classes when the predicted probability of the first class is $\theta$.
\end{remark}

For general $n \ge 3$, we classify the flat neural network surfaces that are cones. Up to adding a polynomial of degree at most $1$, a graph $z = f(x,y)$ on $\Omega$ is a generalized cone with vertex over $P_0 = (x_0, y_0) \in \R^2$ if and only if $(x - x_0, y - y_0)$ lies in the kernel of $\nabla^2 f$, that is,
\begin{equation}\label{eq:euler_xy}
(x - x_0)f_{xx} + (y - y_0)f_{xy} = 0, \qquad (x - x_0)f_{xy} + (y - y_0)f_{yy} = 0 \qquad \text{on } \Omega.
\end{equation}

\begin{theorem}[Classification of conical flat neural network surfaces for general $n$]\label{thm:n_cone}
Let $n \ge 3$, assume \eqref{eq:as1}, \eqref{eq:as2}, and \eqref{eq:as3}, and suppose that $\sigma$ is not a polynomial on $I$. Then the graph $z = f(x,y)$ satisfies the conical equations \eqref{eq:euler_xy} on $\Omega$ with respect to a point $P_0 = (x_0, y_0) \in \R^2$ if and only if the following three conditions hold:
\begin{enumerate}
\item[(i)] There exists $t_0 \notin I$ such that all $n$ lines $u_i = t_0$ concur at $P_0$, that is,
\begin{equation}\label{eq:n_concurrent}
u_1(P_0) = u_2(P_0) = \dots = u_n(P_0) = t_0;
\end{equation}
\item[(ii)] Setting $U_i(x,y) := u_i(x,y) - t_0 = a_i(x - x_0) + b_i(y - y_0)$, the coefficients satisfy the balancing identity
\begin{equation}\label{eq:ncond}
\sum_{i=1}^n c_i U_i(x,y) \equiv 0 \qquad \Longleftrightarrow \qquad \sum_{i=1}^n c_i a_i = 0, \quad \sum_{i=1}^n c_i b_i = 0;
\end{equation}
\item[(iii)] There exist a constant $\kappa \neq 0$ and a polynomial $q(t)$ of degree at most $n - 2$ with $\sum_{i=1}^n c_i\,q''(u_i(x,y))(U_i(x,y))^2 \equiv 0$ such that
\begin{equation}\label{eq:n_sigma_cone}
\sigma(t) = \kappa\,(t - t_0)\log|t - t_0| + q(t) \qquad (t \in I).
\end{equation}
\end{enumerate}
In this case, the polynomial terms of degree $\ge 2$ in $q(u_i)$ cancel identically in $f(x,y)$, so that
\begin{equation}\label{eq:n_f_cone}
f(x,y) = \kappa \sum_{i=1}^n c_i U_i(x,y)\log|U_i(x,y)| + (\text{a polynomial of degree} \le 1)
\end{equation}
on $\Omega$.
\end{theorem}

\begin{proof}
Suppose first that \eqref{eq:euler_xy} holds on $\Omega$. Set
\begin{equation}\label{eq:ti}
\begin{gathered}
t_i := u_i(P_0) = a_i x_0 + b_i y_0 + d_i,\\
a_i(x - x_0) + b_i(y - y_0) = u_i(x,y) - t_i \qquad (1 \le i \le n).
\end{gathered}
\end{equation}
Substituting \eqref{eq:fxx}, \eqref{eq:fxy}, and \eqref{eq:fyy} into \eqref{eq:euler_xy} gives
\begin{align}
0 &= (x - x_0)f_{xx} + (y - y_0)f_{xy} = \sum_{i=1}^n a_i\bigl(a_i(x - x_0) + b_i(y - y_0)\bigr)s_i \notag\\
  &= \sum_{i=1}^n a_i\,\Phi_i(u_i), \label{eq:cone_sys1}\\
0 &= (x - x_0)f_{xy} + (y - y_0)f_{yy} = \sum_{i=1}^n b_i\bigl(a_i(x - x_0) + b_i(y - y_0)\bigr)s_i \notag\\
  &= \sum_{i=1}^n b_i\,\Phi_i(u_i), \label{eq:cone_sys2}
\end{align}
where
\begin{equation}\label{eq:Phi_def}
\Phi_i(t) := c_i(t - t_i)\,\sigma''(t) \qquad (t \in I,\ 1 \le i \le n).
\end{equation}
Multiplying \eqref{eq:cone_sys1} by $b_n$ and \eqref{eq:cone_sys2} by $-a_n$ and adding the two equations eliminates the $i = n$ term (since $a_n b_n - b_n a_n = 0$), yielding
\begin{equation}\label{eq:cone_elim_n}
\sum_{i=1}^{n-1} D_{in}\,\Phi_i(u_i) = 0 \qquad \text{on } \Omega.
\end{equation}
Applying the composition of commuting differential operators $\partial_2 \partial_3 \cdots \partial_{n-1}$ from \eqref{eq:dj} to \eqref{eq:cone_elim_n} annihilates all terms with $2 \le i \le n - 1$ by \eqref{eq:dj_chain}, leaving
\begin{equation}\label{eq:Phi1_ode}
D_{1n}\left(\prod_{j=2}^{n-1} (-D_{1j})\right) \Phi_1^{(n-2)}(u_1) = 0 \qquad \text{on } \Omega.
\end{equation}
By \eqref{eq:as2}, $\Phi_1^{(n-2)} = 0$ on $u_1(\Omega)$, and hence on $I$ by \eqref{eq:as3}. Repeating this elimination for each index $i$, we obtain polynomials $P_i(t)$ of degree at most $n - 3$ such that
\begin{equation}\label{eq:Pi_rel}
(t - t_i)\,\sigma''(t) = P_i(t) \qquad (\forall t \in I).
\end{equation}

If $P_i(t_i) = 0$, then $P_i(t) = (t - t_i)Q_i(t)$ for a polynomial $Q_i$, and \eqref{eq:Pi_rel} gives $\sigma'' = Q_i$ on $I$, contradicting the hypothesis that $\sigma$ is not a polynomial. Hence $P_i(t_i) \neq 0$ for every $i$. For any $1 \le i, j \le n$, multiplying \eqref{eq:Pi_rel} by $(t - t_j)$ gives
\begin{equation}\label{eq:Pi_Pj}
(t - t_j)P_i(t) = (t - t_i)(t - t_j)\,\sigma''(t) = (t - t_i)P_j(t) \qquad (\forall t \in I).
\end{equation}
Both sides of \eqref{eq:Pi_Pj} are polynomials, so \eqref{eq:Pi_Pj} holds on $\R$, and $t = t_i$ gives $(t_i - t_j)P_i(t_i) = 0$. Hence $t_1 = t_2 = \dots = t_n =: t_0$, which proves \eqref{eq:n_concurrent}. If $t_0 \in I$, then setting $t = t_0$ in \eqref{eq:Pi_rel} gives $P_1(t_0) = 0$, a contradiction. Hence $t_0 \notin I$.

Consequently, $P_1 = \dots = P_n$, and we write
\begin{equation}\label{eq:P1_expand}
P_1(t) = \kappa + \sum_{m=1}^{n-3} \mu_m (t - t_0)^m, \qquad \kappa := P_1(t_0) \neq 0.
\end{equation}
Then \eqref{eq:Pi_rel} reads
\begin{equation}\label{eq:sigma_dd_cone}
\sigma''(t) = \frac{\kappa}{t - t_0} + \sum_{m=1}^{n-3} \mu_m (t - t_0)^{m-1} \qquad (t \in I).
\end{equation}
Integrating \eqref{eq:sigma_dd_cone} twice on $I$ yields \eqref{eq:n_sigma_cone} with
\begin{equation}\label{eq:q_def}
q(t) = \sum_{m=1}^{n-3} \frac{\mu_m}{m(m+1)}(t - t_0)^{m+1} + \ell(t), \qquad \deg \ell \le 1.
\end{equation}
Since
\begin{equation}\label{eq:Phi_P1}
\Phi_i(u_i) = c_i P_1(u_i) = c_i\Bigl(\kappa + \sum_{m=1}^{n-3} \mu_m U_i^m\Bigr),
\end{equation}
\eqref{eq:cone_sys1} and \eqref{eq:cone_sys2} become
\begin{equation}\label{eq:cone_hom_expand}
\begin{gathered}
\kappa \sum_{i=1}^n c_i a_i + \sum_{m=1}^{n-3} \mu_m \sum_{i=1}^n c_i a_i U_i^m = 0,\\
\kappa \sum_{i=1}^n c_i b_i + \sum_{m=1}^{n-3} \mu_m \sum_{i=1}^n c_i b_i U_i^m = 0
\end{gathered}
\end{equation}
on $\Omega$. Since each $U_i$ is homogeneous of degree $1$ in $(x - x_0, y - y_0)$, each homogeneous component of \eqref{eq:cone_hom_expand} vanishes on $\R^2$. Since $\kappa \neq 0$, the degree-$0$ component gives \eqref{eq:ncond}. For $1 \le m \le n - 3$, multiplying the degree-$m$ components by $x - x_0$ and $y - y_0$ and adding gives
\begin{equation}\label{eq:mu_m}
\mu_m \sum_{i=1}^n c_i U_i^{m+1} \equiv 0 \qquad \text{on } \R^2,
\end{equation}
which is equivalent to $\sum_{i=1}^n c_i\,q''(u_i)U_i^2 \equiv 0$. Hence $\sum_{i=1}^n c_i\,q(u_i)$ is a polynomial of degree at most $1$, which gives \eqref{eq:n_f_cone}.

Conversely, if (i), (ii), and (iii) hold, then \eqref{eq:n_f_cone} holds, and the same calculation as in \eqref{eq:hom}, using \eqref{eq:ncond}, shows that $f(x,y)$ (minus its affine part) is positively homogeneous of degree $1$ in $(x - x_0, y - y_0)$. Thus Euler's homogeneity relations \eqref{eq:euler_xy} hold on $\Omega$.
\end{proof}

\begin{remark}[Polynomial cylinders]\label{rmk:cubic}
If $n \ge 2$ and $z = f(x,y)$ is a generalized cylinder on a nonempty connected open subdomain $\Omega \subset \R^2$, then \eqref{eq:d0f} holds on $\Omega$, and the argument from \eqref{eq:cyl2} to \eqref{eq:cyl3}, together with \eqref{eq:as3}, shows that $\sigma$ is a polynomial of degree at most $n - 1$.

This bound, and hence the bound $n - 1$ in Theorem~\ref{thm:global}, is attained. For $n = 4$, take $\sigma(t) = t^3$, $d_i = 0$, and
\begin{equation}\label{eq:cubic_ex}
\begin{gathered}
(w_1, w_2, w_3, w_4) = \bigl((1,0),\,(0,1),\,(1,1),\,(1,-1)\bigr),\\
(c_1, c_2, c_3, c_4) = (6, -3, 3, -1).
\end{gathered}
\end{equation}
Then
\begin{equation}\label{eq:cubic}
f(x,y) = 6x^3 - 3y^3 + 3(x + y)^3 - (x - y)^3 = (2x + y)^3,
\end{equation}
so the graph is a flat cylinder on $\R^2$. For general $n$, the $(n-1)$-th powers of the pairwise non-proportional linear forms $a_i x + b_i y$ form a basis of the space of homogeneous polynomials of degree $n - 1$ in $(x,y)$. Thus, for any linear form $L$ not proportional to any of them,
\begin{equation}\label{eq:Ln}
L^{n-1} = \sum_{i=1}^n c_i (a_i x + b_i y)^{n-1}, \qquad c_i \neq 0 \quad (1 \le i \le n),
\end{equation}
and $\sigma(t) = t^{n-1}$ with $d_i = 0$ gives the flat cylinder $z = L^{n-1}$.

By the first paragraph and Theorem~\ref{thm:n_cone}, for non-polynomial $\sigma$ and $n \ge 4$, it remains open whether the graph can be a tangent developable surface in $\I^3$ on a proper subdomain $\Omega \subsetneq \R^2$.
\end{remark}

\begin{remark}[Flat neural network surfaces in $\E^3$ and $\L^3$]\label{rmk:EL}
For the graph $z = f(x,y)$ viewed as a spacelike surface in $\L^3$ (that is, $f_x^2 + f_y^2 < 1$), the Gauss curvature is
\begin{equation}\label{eq:KL}
K_{\L} = -\frac{K_{\I}}{(1 - f_x^2 - f_y^2)^2}
\end{equation}
up to a sign convention. Hence, by \eqref{eq:KE} and \eqref{eq:KL}, Proposition~\ref{prop:n2flat}, Theorems~\ref{thm:global} and~\ref{thm:n3}, and the first paragraph of Remark~\ref{rmk:cubic} also hold in $\E^3$ and for spacelike surfaces in $\L^3$, and so does Theorem~\ref{thm:n_cone}, since \eqref{eq:euler_xy} does not involve the metric. The results on mean curvature do not extend in this way, since the mean curvatures \eqref{eq:HE_HL} in $\E^3$ and $\L^3$ depend nonlinearly on $f_x$ and $f_y$.
\end{remark}

\subsection*{Acknowledgement}
I sincerely thank Professor Seong-Deog Yang from the Department of Mathematics at Korea University for his valuable guidance and encouragement in the study of isotropic geometry.

\end{document}